\documentclass[12pt,reqno]{amsart}
\usepackage[T1]{fontenc}
\usepackage{lmodern,amssymb,microtype}
\DeclareMicrotypeSet[expansion]{maintext}{encoding=T1, size={12}}
\UseMicrotypeSet[expansion]{maintext}
\usepackage[letterpaper,textwidth=35.25pc,textheight=54.6pc,centering]{geometry}
\usepackage{xcolor}
\usepackage[colorlinks=true,linkcolor=blue!55!black,citecolor=blue!55!black,urlcolor=blue!55!black]{hyperref}
\hypersetup{pdftitle={Cyclic quotients and Berger's uniform pinching problem},
pdfsubject={Sectional curvature, circle actions and Reidemeister torsion},pdfauthor={}}
\newtheorem{theorem}{Theorem}[section]
\newtheorem{proposition}[theorem]{Proposition}
\newtheorem{lemma}[theorem]{Lemma}
\newtheorem{corollary}[theorem]{Corollary}

\numberwithin{equation}{section}
\newcommand{\Z}{\mathbb Z}
\newcommand{\F}{\mathbb F}
\newcommand{\ii}{\mathbf i}
\newcommand{\jj}{\mathbf j}
\newcommand{\kk}{\mathbf k}
\newcommand{\imag}{\mathrm i}
\newcommand{\SO}{\mathrm{SO}}
\newcommand{\arx}[1]{\href{https://arxiv.org/abs/#1}{arXiv:\allowbreak #1}}
\DeclareMathOperator{\pin}{pin}
\title[Cyclic quotients and uniform pinching]{Cyclic quotients and Berger's\\ uniform pinching problem}

\author[Z. Jiang]{Zuohai Jiang}
\address[Jiang]{School of Mathematics and Statistics, Guangxi Normal University, Guilin 541006, P.R. China}
\email{jiangzuohai08@163.com}
\author[Y. Liu]{Yongtao Liu}
\address[Liu]{School of Mathematics and Statistics, Ningxia University, Yinchuan 750021, P.R. China}
\email{cnu\_ytliu@163.com}
\thanks{ZHJ is partially supported by the NSFC (No.~12561009). YTL is partially supported by Natural Science Foundation of Ningxia (No.~2026AAC030089) and the NSFC (No.~12661011).}
\date{}

\begin{document}
\begin{abstract}
We construct a sequence of positively curved quotients of $S^2\times S^3$ by cyclic groups of prime order. Their optimal pinching constants tend to zero, giving a negative answer to Berger's uniform pinching problem in dimension five. Using Reidemeister torsion, we show that on the $r$th quotient every effective circle action with nonzero orbit class has an isotropy subgroup of order at least $r+1$. If a subsequence admitted a common positive pinching bound, collapse theory would yield such actions with uniformly bounded isotropy orders, a contradiction.
\end{abstract}
\maketitle
\vspace{-1.7\baselineskip}

\section{Introduction}

For a closed positively curved manifold $M$, the \emph{optimal pinching constant} is defined by
\[
 \pin(M)=\sup_{\sec_g>0}\frac{\min\sec_g}{\max\sec_g}.
\]
We take the minimum and maximum over all tangent two-planes and the supremum over all positively curved metrics $g$ on $M$. Berger \cite[p.~81]{Ber} asked whether, for each fixed $n$, $\inf_M\pin(M)>0$ as $M$ ranges over all closed positively curved $n$-manifolds. Equivalently, can we choose $\delta(n)>0$ so that every such manifold admits a metric with $\delta(n)\le\sec\le1$?

In dimension two, $\pin(M)=1$ by the Gauss--Bonnet theorem and the classification of surfaces. The same result holds in dimension three by Hamilton's theorem \cite[Theorem~1.1]{Ham}.

In dimension seven, Grove, Wilking and Ziller \cite[Theorems~A and~C, pp.~35--37]{GWZ} introduced two families of manifolds, $P_k$ and $Q_k$. Each $P_k$ is two-connected and has $\pi_3(P_k)\cong\Z/k\Z$.
Furthermore, Ge, Qian and Tuschmann \cite[Theorem~1.1]{GQT} recently constructed positively curved metrics on all $P_k$ and $Q_k$. If infinitely many $P_k$ admitted metrics with a common positive pinching bound, the Bonnet--Myers theorem would give a uniform diameter bound after rescaling. Since $\pi_2(P_k)=0$, the $\pi_2$-finiteness theorem for positively pinched manifolds, proved independently by Fang and Rong \cite{FR99,FR02} and Petrunin and Tuschmann \cite{PT}, would then allow only finitely many diffeomorphism types. Yet the groups $\pi_3(P_k)$ are pairwise nonisomorphic. Thus $\pin(P_k)\to0$, giving a negative answer to Berger's uniform pinching problem in dimension seven \cite[Corollary~1.2 and Remark~1.3]{GQT}.

The simply connected manifolds $P_k$ have distinct homotopy types. Can $\pin(M)$ still tend to zero if the universal cover is fixed up to diffeomorphism? We answer this question affirmatively in dimension five, the lowest possible odd dimension. In our examples $\pi_2(M)\cong\Z$, so the $\pi_2$-finiteness theorem does not apply. We use circle actions to prove the following result.

\begin{theorem}\label{main}
For every integer $r\ge1$ and every prime $p>(2r+1)(r+1)$, there exists a closed orientable positively curved five-manifold $M_{r,p}$ with universal cover diffeomorphic to $S^2\times S^3$ and
\[
  \pi_1(M_{r,p})\cong\Z/p\Z,\qquad \pi_2(M_{r,p})\cong\Z .
\]
These manifolds can be chosen so that
\begin{equation}\label{limit}
 \lim_{r\to\infty}\ \sup_{\substack{p\ \mathrm{prime}\\p>(2r+1)(r+1)}}\pin(M_{r,p})=0 .
\end{equation}
\end{theorem}

Theorem~\ref{main} gives a negative answer to Berger's uniform pinching problem in dimension five, even for cyclic quotients of $S^2\times S^3$.

For fixed $r$, one positively curved metric on the cover descends to every $M_{r,p}$ with $p$ admissible. Thus $\pin(M_{1,p})$ is bounded away from zero independently of $p$. By \eqref{limit}, $\frac{\pin(M_{1,p})}{\pin(M_{r,p})}\to\infty$ as $r\to\infty$ uniformly over all admissible $p$, although the two manifolds have isomorphic fundamental groups and diffeomorphic universal covers.

We now outline the construction of $M_{r,p}$ and the proof of Theorem~\ref{main}. We realize $S^2\times S^3$ as the total space $X_{2r+1}$ of the circle bundle over $S^2\times S^2$ with the first Chern class $(2r+1,1)$ in the basis of Hopf classes. Rotations of the two spheres through the same angle lift to an effective action of a circle $T$ on $X_{2r+1}$. The four fibers over pairs of poles are $T$-orbits with isotropy orders $r,r,r+1,r+1$. All other orbits are free. For primes $p>r+1$, the subgroup $C_p\subset T$ of order $p$ acts freely. We set $M_{r,p}=X_{2r+1}/C_p$.

For $r=1$, Alattar, Corro and Harvey \cite[v1, Proposition~2.4]{ACH} observed that Ottenburger's deformation \cite[Sections~5--7]{O} preserves $T$. Their revised proof \cite[v2, proof of Theorem~A]{ACH} uses a different action, the free $\mathrm{Sp}(1)$-action of X.~Jiang \cite[Theorem~1.1]{Jia}. Ge, Jiang, Qian and Tuschmann \cite[Proposition~2.1]{GJQT} gave an explicit $T$-invariant perturbation for $r=1$. Using spherical harmonics of degrees $2r$ and $2r+2$, we extend this construction to all $r\ge1$ (Proposition~\ref{metric}). The metric descends to $M_{r,p}$.

We prove \eqref{limit} by contradiction. A pinched metric on $M_{r,p}$ need not be invariant under the residual circle $T/C_p$. We therefore consider all effective circle actions for which a full turn represents a nonzero \emph{orbit class} in $\pi_1(M_{r,p})$. Let $\mathcal I(M_{r,p})$ be the minimum, over these actions, of the largest isotropy order.

If \eqref{limit} fails, there exist $\delta>0$, integers $r_i\to\infty$ and primes $p_i>(2r_i+1)(r_i+1)$ with $\pin(M_{r_i,p_i})>\delta$. After rescaling, we obtain metrics with $\delta\le\sec\le1$. Since $p_i\to\infty$, volume comparison on the universal covers forces the quotients to collapse. Proposition~\ref{collapse} then gives $\mathcal I(M_{r_i,p_i})\le C(\delta)$ for all large $i$.

Proposition~\ref{sharp}, however, gives $\mathcal I(M_{r,p})=r+1$. Identify $\pi_1(M_{r,p})$ with $\Z/p\Z$ so that the residual action has orbit class $1$. Over the pairs of poles, a full turn traverses each orbit $r$ or $r+1$ times. One circuit thus represents $r^{-1}$ or $(r+1)^{-1}$ modulo~$p$. We construct an equivariant Morse function with precisely these four critical orbits. Their indices are even, so their contributions to the signed counts cannot cancel. Reidemeister torsion detects both classes up to sign for every action under consideration (Corollary~\ref{detect}). The inequality $p>(2r+1)(r+1)$ then forces an isotropy order of at least $r+1$, which the residual action attains.

Thus $r_i+1=\mathcal I(M_{r_i,p_i})\le C(\delta)$ for all large $i$, contradicting $r_i\to\infty$. This proves Theorem~\ref{main}.

After the preliminaries in Section~\ref{tools}, we study isotropy orders and Reidemeister torsion in Section~\ref{orders}. We construct the quotients and prove Theorem~\ref{main} in Section~\ref{quotients}. Appendix~\ref{appmetric} gives the metric construction.

\section{Preliminaries}\label{tools}

\subsection{Orbit classes and isotropy subgroups}\label{orbits}
All group actions are smooth. For a compact Lie group $L$ acting on $M$, we write $L_x=\{\ell\in L:\ell x=x\}$ for the \emph{isotropy subgroup} at $x$. The action is effective if $\bigcap_x L_x=\{1\}$. We write $L^\circ$ for the identity component, $\pi_0(L)=L/L^\circ$ for the group of components and $|K|$ for the order of a finite group $K$. If $M$ is compact, only finitely many orbit types (conjugacy classes of isotropy subgroups) occur \cite[p.~516]{Mos}.

Suppose a torus acts effectively on a compact connected manifold. Since the torus is abelian, only finitely many isotropy subgroups occur. Choose an invariant metric. Any isometry fixing a nonempty open set is the identity. Each nontrivial isotropy subgroup therefore has a fixed point set with empty interior. Hence the principal isotropy subgroup is trivial.

For a circle action on a connected manifold $M$, the loops $t\mapsto e^{2\pi\imag t}x$, $0\le t\le1$, are freely homotopic as $x$ varies. If $\pi_1(M)$ is abelian, they define a common \emph{orbit class} $u\in\pi_1(M)$, written additively. A fixed point would give a constant loop. Hence if $u\ne0$, all isotropy subgroups are proper closed subgroups of $S^1$, and thus finite cyclic.

For $u\ne0$, let $d=|(S^1)_x|$ be the order of the isotropy subgroup. The orbit map $S^1\to S^1x$, $s\mapsto sx$, is a $d$-fold covering, so a full turn traverses the orbit $d$ times. Writing $v$ for the class of one positive circuit, we obtain
\begin{equation}\label{turn}
 u=dv,\qquad v=\big[t\mapsto e^{2\pi\imag t}x\big],\quad 0\le t\le\frac{1}{d}.
\end{equation}
Now identify $\pi_1(M)$ with the additive group of the field $\F_p=\Z/p\Z$ for a prime $p$. We write $p\mid d$ if $p$ divides $d$ and $p\nmid d$ otherwise. Since $u\ne0$, \eqref{turn} implies $p\nmid d$. Thus $v=ud^{-1}$, where $d^{-1}$ is the multiplicative inverse of $d$ modulo~$p$.

On a closed connected manifold $M$ with abelian fundamental group, consider all effective circle actions $\rho$ with nonzero orbit class. If such actions exist, we~define
\[
 \mathcal I(M)=\min_\rho\max_{x\in M}|K_\rho(x)|,
\]
where $K_\rho(x)$ denotes the isotropy subgroup at $x$. For each $\rho$, only finitely many isotropy orders occur, so the maximum is a positive integer. Thus the minimum exists and depends only on the smooth manifold $M$.

\subsection{Affine bundles and fiber translations}\label{affinetools}
Let $N=\Lambda\backslash H$ be a compact \emph{nilmanifold}, where $H$ is a simply connected nilpotent Lie group and $\Lambda$ is a discrete cocompact subgroup acting by left translations. The left-invariant vector fields on $H$ descend to $N$. Declaring these fields parallel defines the canonical flat connection on $N$. A diffeomorphism of $N$ is \emph{affine} if it preserves this connection. We denote the group of all such diffeomorphisms by $\operatorname{Aff}(N)$.

A smooth bundle $f\colon F\to Y$ with fiber $N$ is \emph{affine} if its structure group reduces to $\operatorname{Aff}(N)$. In other words, $f$ admits local trivializations whose transition maps are affine. Suppose $F$ and $Y$ carry right actions of a Lie group $G$. We call $f$ a \emph{$G$-equivariant affine bundle} if $f(vg)=f(v)g$ and each map $v\mapsto vg$ from $f^{-1}(y)$ to $f^{-1}(yg)$ is affine in these trivializations.
\enlargethispage{1.6\baselineskip}

When $N$ is the torus $T=\mathbb R^d/\Z^d$, every affine transformation of $T$ has the form
\[
 \varphi(z)=Az+b,\qquad A\in\mathrm{GL}(d,\Z),\quad b\in T.
\]
For the translation $\tau_t(z)=z+t$, we have
\begin{equation}\label{conjugate}
 \varphi\circ\tau_t\circ\varphi^{-1}=\tau_{At}.
\end{equation}
Thus $\varphi$ commutes with all $\tau_t$ exactly when $A=I$.

Each transition map of an affine torus bundle induces its linear part $A$ on $H_1(T;\Z)\cong\Z^d$. The matrices $A$ are locally constant since $\mathrm{GL}(d,\Z)$ is discrete. Their products along loops at $y$ define the \emph{monodromy} action of $\pi_1(Y,y)$ on $H_1(f^{-1}(y);\Z)$. If $Y$ is connected and this action is trivial, a basis of $H_1(f^{-1}(y);\Z)$ extends consistently to all fibers. In the resulting charts $A=I$ on overlaps, so by \eqref{conjugate} the local translations define a free $T$-action on $F$.

\subsection{Frame bundles and singular fibrations}\label{frameinput}
Let $(M_i,g_i,x_i)$ be complete connected Riemannian $n$-manifolds with a uniform lower bound on Ricci curvature. Suppose that $(M_i,g_i,x_i)\to(X,d,x)$ in the pointed Gromov--Hausdorff sense. We call the sequence \emph{noncollapsing} if the Riemannian volumes of the unit balls satisfy $\operatorname{vol}_{g_i}(B_1(x_i))\ge v>0$ for some constant $v$ and all $i\ge1$. Otherwise, the sequence \emph{collapses}. By Cheeger and Colding \cite[Theorems~3.1 and~5.9]{CC}, collapse is equivalent to $\operatorname{vol}_{g_i}(B_1(x_i))\to0$. Equivalently, the Hausdorff dimension of $X$ satisfies $\dim_{\mathrm H}X<n$.

Assume now that $X$ is compact and the $M_i$ are closed with $|\sec_{g_i}|\le1$. In the noncollapsing case, Perelman's stability theorem \cite[Theorem~0.3]{Per} implies that $M_i$ is homeomorphic to $X$ for all large $i$.

In the collapsing case, assume the $M_i$ are oriented and put $G=\SO(n)$. The oriented orthonormal frame bundles of the original metrics admit an equivariantly convergent subsequence \cite[Lemma~2.2]{NT}. To obtain a smooth limit for the frame bundles, we first smooth the metrics on $M_i$.

Fix $\epsilon>0$ independently of $i$. By Abresch's smoothing theorem \cite{Abr} (see \cite[Theorem~1.12]{CFG}), there are metrics $\tilde g_{i,\epsilon}$ on $M_i$ satisfying
\[
\begin{gathered}
 e^{-\epsilon}g_i\le \tilde g_{i,\epsilon}\le e^\epsilon g_i,\qquad
 \sup\nolimits_{M_i}\bigl|\widetilde\nabla_{i,\epsilon}-\nabla_i\bigr|_{g_i}\le\epsilon,\\
 \sup\nolimits_{M_i}\bigl|\widetilde\nabla_{i,\epsilon}^{\,k}\mathrm{Rm}(\tilde g_{i,\epsilon})\bigr|_{\tilde g_{i,\epsilon}}
 \le C(n,k,\epsilon)\qquad(k\ge0).
\end{gathered}
\]
Here $\nabla_i$ and $\widetilde\nabla_{i,\epsilon}$ denote the Levi--Civita connections of $g_i$ and $\tilde g_{i,\epsilon}$, respectively. Their difference is a $(1,2)$-tensor. We keep $\epsilon$ fixed because the bounds on the covariant derivatives of curvature may deteriorate as $\epsilon\to0$ \cite[Section~2, (2.6)]{Fuk88}.

Let $q_i\colon F_i\to M_i$ be the oriented orthonormal frame bundle of $(M_i,\tilde g_{i,\epsilon})$. The group $G$ acts on frames $v\colon\mathbb R^n\to T_xM_i$ by $va=v\circ a$. We equip $F_i$ with the canonical metric $\hat g_{i,\epsilon}$ \cite[Notation~1.3]{Fuk88}. We lift $\tilde g_{i,\epsilon}$ to the horizontal spaces of $\widetilde\nabla_{i,\epsilon}$ and give each fiber a fixed bi-invariant metric on $G$. We take the two distributions to be orthogonal. Thus $q_i\colon(F_i,\hat g_{i,\epsilon})\to(M_i,\tilde g_{i,\epsilon})$ is a Riemannian submersion.

For fixed $\epsilon$, the estimates above give uniform bounds on the curvature tensor of $\hat g_{i,\epsilon}$ and all its covariant derivatives. We can therefore apply the following form of the equivariant fibration theorem \cite{Fuk88,CFG}.

\begin{theorem}\label{framefibration}
Let $(M_i,g_i)$ be closed connected oriented $n$-manifolds with $|\sec_{g_i}|\le1$ collapsing to a compact space $(X,d)$. Fix $\epsilon>0$ and form $(F_i,\hat g_{i,\epsilon})$ as above, with $G=\SO(n)$. After passing to a subsequence, the following hold.
\begin{enumerate}
\item We have equivariant Gromov--Hausdorff convergence
\[
 (F_i,\hat g_{i,\epsilon},G)\xrightarrow{\mathrm{eqGH}}(Y,h,G),
\]
where $Y$ is a compact connected smooth $G$-manifold and $h$ is a smooth $G$-invariant Riemannian metric. The smoothed manifolds $(M_i,\tilde g_{i,\epsilon})$ converge to the metric quotient $(X_\epsilon,d_\epsilon)=(Y,h)/G$, which is bi-Lipschitz homeomorphic to $(X,d)$.
\item For all sufficiently large $i$, there is a smooth $G$-equivariant affine bundle $f_i\colon F_i\to Y$ with connected nilmanifold fibers. For each $y\in Y$ and $g\in G$, right translation by $g$ induces an affine diffeomorphism
\[
 f_i^{-1}(y)\longrightarrow f_i^{-1}(yg),\qquad v\longmapsto vg.
\]
\item Let $q\colon Y\to X_\epsilon$ be the orbit projection. The map $f_i$ induces a singular fibration $\bar f_i\colon M_i\to X_\epsilon$ whose fibers are infra-nilmanifolds. The following diagram commutes.
\begin{equation}\label{framesquare}
\begin{array}{ccc}
 (F_i,\hat g_{i,\epsilon},G) & \xrightarrow{\quad f_i\quad} & (Y,h,G)\\[2pt]
 \big\downarrow\rlap{$\scriptstyle\,q_i$} && \big\downarrow\rlap{$\scriptstyle\,q$}\\
 (M_i,\tilde g_{i,\epsilon}) & \xrightarrow{\quad\bar f_i\quad} & (X_\epsilon,d_\epsilon) .
\end{array}
\end{equation}
For each $y\in Y$, the projection $q_i$ induces a homeomorphism
\[
 f_i^{-1}(y)/G_y \xrightarrow{\ \cong\ } \bar f_i^{-1}(q(y)).
\]
\end{enumerate}
\end{theorem}

Since $(F_i,\hat g_{i,\epsilon})/G=(M_i,\tilde g_{i,\epsilon})$, equivariant convergence gives $(M_i,\tilde g_{i,\epsilon})\to(X_\epsilon,d_\epsilon)$ \cite[Lemma~1.11]{Fuk88}. The identity maps from $(M_i,g_i)$ to $(M_i,\tilde g_{i,\epsilon})$ are $e^{\frac{\epsilon}{2}}$-bi-Lipschitz. The same bound passes to the limit \cite[Lemma~2.3]{Fuk88}, so $\dim_{\mathrm H}X_\epsilon=\dim_{\mathrm H}X$.

Since $q\circ f_i$ is $G$-invariant, it descends to a continuous surjection $\bar f_i$ on $M_i$. Fix $y\in Y$ and set $N=f_i^{-1}(y)$. Each $G$-orbit in $f_i^{-1}(yG)$ meets $N$ in a single $G_y$-orbit. Thus $q_i$ induces the bijection in~(3), which is a homeomorphism by compactness.

The group $G_y$ acts freely on $N$ and, by~(2), preserves its affine structure. Its identity component $G_y^\circ$ acts by central translations \cite[p.~367, (A1.2)--(A1.3)]{CFG}, so $N/G_y^\circ$ is a nilmanifold. The finite group $\pi_0(G_y)$ acts freely on this nilmanifold by affine diffeomorphisms. The quotient $N/G_y$ is therefore an infra-nilmanifold of dimension $\dim N-\dim G_y$, which may vary with $y$.

In Proposition~\ref{collapse} we use the fact that $|\pi_0(G_y)|$ is bounded independently of $i$ and $y$, since the fixed $G$-manifold $Y$ has only finitely many orbit types.

\subsection{Critical orbits}\label{critical}
For a circle action without fixed points, an invariant function is \emph{equivariant Morse} if its Hessian is nondegenerate on the normal space to each critical orbit. Fix an invariant metric. At a point of a critical orbit, let $K$ be the isotropy subgroup and $V^\pm$ the positive and negative eigenspaces of the normal Hessian. The index is $\lambda=\dim V^-$. The positive and negative normal bundles along the orbit are $S^1\times_K V^\pm$, where $(s,w)\sim(sh^{-1},hw)$ for $h\in K$.

The function is \emph{special} if its index at each critical orbit equals the index of its restriction to the corresponding orbit type stratum. In a normal slice, this stratum corresponds locally to the fixed subspace of $K$. Thus the restricted index is $\dim (V^-)^K$. For a special function this equals $\dim V^-$, and hence $K$ acts trivially on $V^-$. Mayer \cite{May} proved that every smooth circle action on a closed manifold admits a special equivariant Morse function (see also \cite[Definition~9 and Lemma~10]{H}).

\section{Isotropy subgroups of circle actions}\label{orders}
One effective circle action with nonzero orbit class suffices to bound $\mathcal I(M)$ from above. A lower bound must hold for every such action.

\subsection{A uniform bound from collapse}
Fang and Rong \cite[Lemma~2.1]{FR09} bounded isotropy orders for local circle actions in codimension-one collapse. Here we need a global circle action whose orbit class is nonzero. Our proof avoids the centrality argument in \cite[proof of Theorem~A]{FR09} discussed by Ottenburger \cite[Section~7]{ON}.

\begin{proposition}\label{collapse}
For every $\delta>0$ there exist constants $C(\delta),p_0(\delta)>0$ with the following property. Let $M$ be a closed connected orientable Riemannian five-manifold with $\delta\le\sec_M\le1$, $\pi_2(M)\ne0$ and $\pi_1(M)\cong\Z/p\Z$ for a prime $p>p_0(\delta)$. Then $M$ admits an effective circle action with nonzero orbit class for which every isotropy subgroup has order at most $C(\delta)$.
\end{proposition}

We construct torus actions on the frame bundles that induce circle actions on the base manifolds. For Lemmas~\ref{limitdim}--\ref{frameaction}, fix $\delta>0$ and let $(M_i,g_i)$ be closed connected orientable five-manifolds with $\delta\le\sec_{g_i}\le1$, $\pi_2(M_i)\ne0$ and $\pi_1(M_i)\cong\Z/p_i\Z$ for primes $p_i\to\infty$. The exponents of these fundamental groups are unbounded, so the stability theorem of Fang and Rong \cite{FR02} does not apply. Choose an orientation on each $M_i$. Let $\Gamma_i$ be the deck group of the universal cover $\widetilde M_i$.

\begin{lemma}\label{limitdim}
A subsequence of $(M_i,g_i)$ collapses to a compact four-dimensional Alexandrov space $X$.
\end{lemma}

\begin{proof}
The Bonnet--Myers theorem gives $\operatorname{diam}(M_i,g_i)\le\frac{\pi}{\sqrt{\delta}}$. A subsequence converges in the Gromov--Hausdorff sense to a compact Alexandrov space $X$ whose Hausdorff and topological dimensions agree and are at most five \cite[Theorem~8.5 and Corollary~6.5]{BGP}. Let $m$ be their common value. If $m=5$, this subsequence is noncollapsing by Section~\ref{frameinput}. Perelman's stability theorem \cite[Theorem~0.3]{Per} would then imply that $M_i$ is homeomorphic to $X$ for all large $i$, contrary to $|\pi_1(M_i)|=p_i\to\infty$. Thus $m<5$.

Choose $0<m_0<\mathcal H^m(X)$, where $\mathcal H^m$ denotes $m$-dimensional Hausdorff measure. For fixed $X$ and $m_0$, the Gromov--Hausdorff distance from $(M_i,g_i)$ to $X$ eventually satisfies both bounds in Rong's theorem \cite[Theorem~0.3]{R99}. Hence a torus $U_i$ acts on $\widetilde M_i$, with $\Gamma_i$ normalizing $U_i$ and $X\cong(\widetilde M_i/U_i)/\Gamma_i$. The action preserves a positively curved metric \cite[Theorem~3.1, Remark~3.2 and p.~348]{R99}. Replace $U_i$ by its effective quotient, which has the same orbits. Its principal isotropy subgroup is trivial by Section~\ref{orbits}. Since $\Gamma_i$ is finite, $m=\dim(\widetilde M_i/U_i)=5-\dim U_i$.

Let $k$ be the maximal dimension of a torus acting effectively by isometries of this metric. Since $\widetilde M_i$ is closed and simply connected, $k\le3$, with equality only for $S^5$ \cite[Theorem in the Introduction]{GS}. If $k=2$, Rong's theorem \cite[Theorem~0.1]{R5} implies that $\widetilde M_i$ is homeomorphic to $S^5$. Both cases contradict $\pi_2(\widetilde M_i)\cong\pi_2(M_i)\ne0$. Thus $1\le 5-m=\dim U_i\le k\le1$, so $m=4$.
\end{proof}

Fix $\epsilon>0$ independently of $i$ and apply Theorem~\ref{framefibration} with $G=\SO(5)$ to the subsequence of Lemma~\ref{limitdim}. After passing to a further subsequence, the frame bundles $(F_i,\hat g_{i,\epsilon})$ of $(M_i,\tilde g_{i,\epsilon})$ converge $G$-equivariantly to a fixed $(Y,h)$. By part~(1), the limit $X_\epsilon=Y/G$ of the smoothed manifolds is bi-Lipschitz homeomorphic to the original limit $X$. Hence $X_\epsilon$ has Hausdorff and topological dimension four.

For all sufficiently large $i$, we have the diagram \eqref{framesquare}. We first show that the nilmanifold fibers of $f_i$ are tori (see \cite[p.~348]{R99}, which cites \cite[Lemma~1.4]{R96}, and \cite[p.~742]{PT}).

\begin{lemma}\label{torusfiber}
Each $f_i\colon F_i\to Y$ is a $G$-equivariant affine torus bundle.
\end{lemma}

\begin{proof}
Since $\pi_1(G)\cong\Z/2\Z$ and $\pi_1(M_i)$ is finite, the homotopy sequence of $q_i$ shows that $\pi_1(F_i)$ is finite. By part~(2) of Theorem~\ref{framefibration}, each fiber of $f_i$ is a connected nilmanifold $N=\Lambda\backslash H$. The homotopy sequence of $f_i$ contains the exact segment
\[
 \pi_2(Y)\xrightarrow{\partial}\pi_1(N)=\Lambda\longrightarrow\pi_1(F_i)\,.
\]
By exactness, $\Lambda_0=\operatorname{im}\partial$ has finite index in $\Lambda$ and hence is a cocompact lattice in $H$. It is abelian because $\pi_2(Y)$ is abelian.

We show that every element $b\in H$ commuting with $\Lambda_0$ is central. Let $\mathfrak h$ be the Lie algebra of $H$ and $\log$ the inverse of the diffeomorphism $\exp\colon\mathfrak h\to H$. The map $h\mapsto\log(hbh^{-1})$ factors through the compact space $H/\Lambda_0$. For $h=\exp(tV)$ with $V\in\mathfrak h$, its value is
\[
 \exp(t\,\operatorname{ad}V)\log b,\qquad (\operatorname{ad}V)W=[V,W]\quad(W\in\mathfrak h).
\]
Since $\operatorname{ad}V$ is nilpotent, this expression is polynomial in $t$. Compactness forces this polynomial to be constant, equal to $\log b$. Thus $b$ is central. Since $\Lambda_0$ is abelian, it lies in the center of $H$. Every element of $H$ therefore commutes with $\Lambda_0$ and is itself central. A basis of $\Lambda$ gives the desired affine torus coordinates.
\end{proof}

We now show that the fiber translations define a global torus action.

\begin{lemma}\label{frameaction}
In \eqref{framesquare}, let $q_i\colon F_i\to M_i$ be the frame bundle projection for $\tilde g_{i,\epsilon}$ and $f_i\colon F_i\to Y$ the $G$-equivariant affine torus bundle of Lemma~\ref{torusfiber}, with $G=\SO(5)$ and $Y$ fixed. Suppose $\pi_1(M_i)\cong\Z/p_i\Z$ for primes $p_i\to\infty$. Set $d=\dim F_i-\dim Y$ and let $T_i=\mathbb R^d/\Z^d$ be the model fiber of $f_i$.

For all sufficiently large $i$, the following hold.
\begin{enumerate}
\item There is a free $T_i$-action on $F_i$ by fiber translations. It commutes with $G$ and its orbits are precisely the fibers of $f_i$.
\item For every $v\in F_i$, the map $T_i\to M_i$, $t\mapsto q_i(tv)$, induces a surjection on fundamental groups.
\end{enumerate}
\end{lemma}

\begin{proof}
Fix $v\in F_i$ and put $y=f_i(v)$ and $N_i=f_i^{-1}(y)$. The fibers $G$ and $N_i$ are connected, so the homotopy sequences of $q_i$ and $f_i$ give surjections $(q_i)_*$ and $(f_i)_*$ on fundamental groups. Thus $\pi_1(Y)$ is a quotient of the finite group $\pi_1(F_i)$. Since $Y$ is fixed, $p_i>|\pi_1(Y)|$ for all large $i$.

Consider the homomorphism
\[
 ((q_i)_*,(f_i)_*)\colon\pi_1(F_i)\longrightarrow\pi_1(M_i)\times\pi_1(Y).
\]
The image projects onto both factors, so its order is divisible by both $p_i$ and $|\pi_1(Y)|$. These integers are coprime, so the image is the entire product.

In particular, $(q_i)_*$ maps $\ker(f_i)_*$ onto $\pi_1(M_i)$ and $(f_i)_*$ maps $\ker(q_i)_*$ onto $\pi_1(Y)$. Let $j_i\colon N_i\hookrightarrow F_i$ be the inclusion and $\iota_v\colon G\to F_i$ the orbit map $g\mapsto vg$. By exactness, $\ker(f_i)_*=\operatorname{im}(j_i)_*$ and $\ker(q_i)_*=\operatorname{im}(\iota_v)_*$. This gives two surjections
\begin{equation}\label{onto}
 \pi_1(N_i)\xrightarrow{(q_i\circ j_i)_*}\pi_1(M_i),\qquad
 \pi_1(G)\xrightarrow{(f_i\circ\iota_v)_*}\pi_1(Y).
\end{equation}

By the second surjection in \eqref{onto}, every element of $\pi_1(Y,y)$ is represented by a loop $\gamma(s)=yg(s)$, where $g$ is a loop in $G$ based at the identity. By equivariance, $w\mapsto wg(s)$ trivializes $f_i$ along $\gamma$ and is the identity at both endpoints. Hence the monodromy on $H_1(N_i;\Z)$ is trivial.

As in Section~\ref{affinetools}, a basis of $H_1(N_i;\Z)$ extends consistently to all fibers. In the resulting charts, the local translations $t\cdot z=z+t$ agree on overlaps and define a free $T_i$-action transitive on each fiber.

By Theorem~\ref{framefibration}(2), the maps $w\mapsto wg$ are affine between fibers. Their linear parts are independent of the charts because the transition maps are translations. For fixed $y$, the linear part varies continuously with $g$ in the discrete group $\mathrm{GL}(d,\Z)$. Since $G$ is connected, it equals its value at $g=1$, the identity. The actions commute by \eqref{conjugate}.

Since $t\mapsto tv$ identifies $T_i$ with $N_i$, the first map in \eqref{onto} gives (2).
\end{proof}

The next lemma relates the isotropy subgroups of the induced action on $M_i$ to those of the fixed $G$-action on $Y$.

\begin{lemma}\label{descent}
Let $F$ be a closed connected manifold with commuting actions of a compact Lie group $G$ on the right and a torus $T$ on the left. Suppose each action is free. Set $M=F/G$ and $Y=F/T$. Let $K$ be the kernel of the induced $T$-action on $M$ and put $S=T/K$. Then
\[
 M/S\cong Y/G,\qquad \dim S=\dim M-\dim(Y/G),
\]
where $\dim$ denotes topological dimension. For $v\in F$, let $x=[v]_G$ and $y=[v]_T$ denote its two orbits. The relation $vg=tv$ defines an isomorphism $G_y\cong T_x$, and $S_x=T_x/K$. In particular, $\pi_0(G_y)$ maps onto $\pi_0(S_x)$. If $S_x$ is finite, then
\begin{equation}\label{componentbound}
 |S_x|\le|\pi_0(G_y)|\le\max_{z\in Y}|\pi_0(G_z)|<\infty .
\end{equation}
\end{lemma}

\begin{proof}
Both quotients are the orbit space of the joint action on $F$. By Section~\ref{orbits}, the effective $S$-action has trivial principal isotropy subgroup. Its principal orbits have dimension $\dim S$, giving the dimension formula.

For $g\in G_y$, we have $vg\in Tv$. Since $T$ acts freely, there is a unique $t\in T$ with $vg=tv$, and this $t$ fixes $x$. Conversely, each $t\in T_x$ determines a unique $g\in G_y$ by freeness of $G$. The map $g\mapsto t$ is continuous because $t\mapsto tv$ embeds $T$ in $F$. It is a homomorphism, since $vg_j=t_jv$ for $j=1,2$ implies $v(g_1g_2)=t_1vg_2=t_1t_2v$. Thus $G_y\cong T_x$ as compact groups.

The quotient map $T_x\to S_x$ has kernel $K$ and induces a surjection on components. If $S_x$ is finite, each component is a point. This gives the first inequality in \eqref{componentbound}. The final bound follows from finiteness of orbit types on $Y$, since conjugate subgroups have the same number of components.
\end{proof}

\begin{proof}[Proof of Proposition~\ref{collapse}]
Suppose the assertion fails for some $\delta>0$. Taking $C=p_0=i$ for each positive integer $i$, we obtain a manifold $(M_i,g_i)$ as above with $p_i>i$ on which every effective circle action with nonzero orbit class has an isotropy subgroup of order greater than $i$.

We apply Lemma~\ref{limitdim} and then Theorem~\ref{framefibration} with $\epsilon>0$ fixed. We retain the original indices along the resulting subsequence. For all large $i$, the $T_i$-action in Lemma~\ref{frameaction}(1) commutes with $G$ and descends to $M_i=F_i/G$. Let $K_i$ be its kernel on $M_i$ and put $S_i=T_i/K_i$.

Since the fibers of $f_i$ are the $T_i$-orbits, $f_i$ induces a $G$-equivariant diffeomorphism $F_i/T_i\to Y$. For $x=q_i(v)$ and $y=f_i(v)$, part~(3) of Theorem~\ref{framefibration} gives
\[
 \bar f_i^{-1}(q(y))=q_i\bigl(f_i^{-1}(y)\bigr)=q_i(T_i v)=S_i x.
\]
Thus $\bar f_i$ induces a homeomorphism $M_i/S_i\cong X_\epsilon=Y/G$. Lemma~\ref{descent} gives $\dim S_i=5-\dim X_\epsilon=1$. Hence $S_i$ is a circle acting effectively on $M_i$.

The map $t\mapsto q_i(tv)$ is the composite of the quotient map $T_i\to S_i$ and the orbit map $S_i\to M_i$, $s\mapsto sx$. By Lemma~\ref{frameaction}(2), the composite induces a surjection on fundamental groups. Hence so does the orbit map. A generator of $\pi_1(S_i)$ thus maps to a generator of $\pi_1(M_i)$. The orbit class is nonzero, so every isotropy subgroup is finite by Section~\ref{orbits}.

By our choice of $M_i$, some $x_i\in M_i$ satisfies $|(S_i)_{x_i}|>i$. Choose $v_i\in F_i$ with $q_i(v_i)=x_i$ and set $y_i=f_i(v_i)$. Applying \eqref{componentbound} gives
\[
 i<|(S_i)_{x_i}|\le|\pi_0(G_{y_i})|\le\max_{z\in Y}|\pi_0(G_z)|.
\]
Since the $G$-action on $Y$ is fixed, the right-hand side is finite and independent of $i$ by Section~\ref{frameinput}. This is impossible as $i\to\infty$.
\end{proof}

\subsection{Detecting orbits by Reidemeister torsion}
Let $M$ be a closed connected oriented five-manifold and fix an identification $\pi_1(M)\cong\F_p$ for a prime $p$. For an effective circle action with orbit class $u\ne0$, a single positive circuit of an orbit with isotropy order $d$ represents $ud^{-1}$ by \eqref{turn}. We use Reidemeister torsion \cite{Rei,Franz} to detect classes that must occur up to sign for every such action.

Put $\zeta=\exp(\frac{2\pi\imag}{p})$. For $1\le k<p$, let $E_k$ be the unitary complex line local system on $M$ with monodromy $\zeta^{kv}$ around a loop of class $v$. This is well defined since $\zeta^p=1$.

\medskip
\noindent\textit{Torsion convention.}
For a finite CW pair $(X,A)$ and a unitary line local system $E$, let $C_*=C_*(X,A;E)$ be the relative cellular chain complex with boundary maps $\partial_q\colon C_q\to C_{q-1}$. Choosing a unit vector over each oriented relative $q$-cell gives a basis $c_q$ of $C_q$ up to permutation and factors of modulus one.

Suppose $C_*$ is acyclic, so all its homology groups vanish. Choose a basis $b_q$ of $\operatorname{im}\partial_{q+1}$ and lifts $\widetilde b_{q-1}$ of $b_{q-1}$ under $\partial_q$. Since $\ker\partial_q=\operatorname{im}\partial_{q+1}$, the list $(b_q,\widetilde b_{q-1})$ is a basis of $C_q$. The absolute value of the Reidemeister torsion is
\[
 \tau(X,A;E)=\prod_q
 \big|\det\nolimits_{c_q}(b_q,\widetilde b_{q-1})\big|^{(-1)^{q+1}},
\]
where the matrix has the vectors of $(b_q,\widetilde b_{q-1})$ as columns in the basis $c_q$. Changing a lift adds a linear combination of the $b_q$-columns to the corresponding column, leaving the determinant unchanged. Changing $b_q$ introduces factors that cancel in degrees $q$ and $q+1$. We write $\tau(X;E)$ when $A=\varnothing$. For a disjoint union, the torsions of the components multiply.
When $C_*(M;E_k)$ is acyclic, we write $\tau_k(M)=\tau(M;E_k)$.

For a based acyclic chain complex we use the same formula to define $\tau(C_*)$. In a short exact sequence $0\to C'_*\to C_*\to C''_*\to0$ with $C'_*$ and $C''_*$ acyclic, $C_*$ is acyclic as well. For compatible bases, $\tau(C_*)=\tau(C'_*)\tau(C''_*)$ (see Milnor \cite{Mil} and \cite[Theorem~1.19]{N}). In each degree, compatibility means that the basis of $C'_q$ followed by lifts of the basis of $C''_q$ has determinant of modulus one in the basis of $C_q$.

The following formula gives the contribution of one critical orbit.

\begin{lemma}\label{torproduct}
Let $(P,Q)$ be a finite CW pair with relative Euler characteristic $\chi(P,Q)=\chi(P)-\chi(Q)$. Let $\mathcal E_z$ be the pullback to $S^1\times P$ of a unitary line local system on $S^1$ with monodromy $z\ne1$. Then the relative complex is acyclic and
\[
 \tau(S^1\times P,S^1\times Q;\mathcal E_z)=|1-z|^{-\chi(P,Q)}.
\]
\end{lemma}

\begin{proof}
Give $S^1$ one vertex and one oriented edge, so the twisted boundary map is multiplication by $c=z-1$. Write $D_q=C_q(P,Q;\mathbb C)$, with cellular basis $e_q$ and boundary~$\partial$. In degree $q$ the product complex is $D_q\oplus D_{q-1}$ with differential
\[
 d(x,y)=(\partial x+cy,-\partial y).
\]
If $(x,y)$ is a cycle, then $\partial x=-cy$, so $(x,y)=d(0,c^{-1}x)$. This proves acyclicity. Choosing $b_q=d(0,e_q)$ and $\widetilde b_{q-1}=(0,e_{q-1})$ gives the matrix
$\left(\begin{smallmatrix}cI&0\\-\partial&I\end{smallmatrix}\right)$ with determinant $c^{\dim D_q}$. The total exponent of $|c|$ is $\sum_q(-1)^{q+1}\dim D_q=-\chi(P,Q)$.
\end{proof}

\begin{lemma}\label{torsion}
Suppose $S^1$ acts effectively on $M$ with orbit class $u\ne0$. Let $f$ be an equivariant Morse function whose positive and negative normal bundles along each critical orbit are orientable. For each critical orbit $O_j$, let $\lambda_j$ be its index and $d_j=|K_j|$ the order of its isotropy subgroup $K_j$. Then $C_*(M;E_k)$ is acyclic for $1\le k<p$ and
\begin{equation}\label{product}
 \tau_k(M)=\prod_j |1-\zeta^{ku d_j^{-1}}|^{(-1)^{\lambda_j+1}} .
\end{equation}
The orientability assumption holds for every special equivariant Morse function.
\end{lemma}

\begin{proof}
Fix $1\le k<p$. By \eqref{turn}, one positive circuit of $O_j$ represents $v_j=ud_j^{-1}\ne0$. Thus $E_k$ has monodromy $z_j=\zeta^{kv_j}\ne1$ along $O_j$.

As we cross a critical value of $f$, we attach one handle for each critical orbit at that level \cite[Theorem~4.6]{Was}. We use the description in \cite[Definition~1 and Lemmas~7 and~11]{H}. As in Section~\ref{critical}, let $V_j^\pm$ be the positive and negative eigenspaces of the normal Hessian at a point of $O_j$. Write $D(V)$ for the closed unit disk in $V$. The handle $H_j=S^1\times_{K_j}\bigl(D(V_j^-)\times D(V_j^+)\bigr)$ is attached along
\[
 A_j=S^1\times_{K_j}\bigl\{(w_-,w_+)\in
 \partial\bigl(D(V_j^-)\times D(V_j^+)\bigr)\,\bigm|\, \|w_-\|=1\bigr\}.
\]
Only the negative disk factor is restricted to its boundary. Here $h\in K_j$ acts by $(s,w_-,w_+)\mapsto(sh^{-1},hw_-,hw_+)$. For a special function, $K_j$ acts trivially on $V_j^-$, so the negative bundle is trivial. The orientations of $M$, $O_j$ and the negative bundle then orient the positive bundle.

Every orientable real vector bundle over a circle is trivial because its gluing matrix can be joined to the identity. Orthonormal trivializations of the two normal bundles identify $(H_j,A_j)$ with $O_j\times(P_j,Q_j)$, where $P_j=D^{\lambda_j}\times D^{4-\lambda_j}$ and
\[
 Q_j=\bigl\{(x,y)\in\partial\bigl(D^{\lambda_j}\times D^{4-\lambda_j}\bigr)
 \,\bigm|\, \|x\|=1\bigr\}
 =(\partial D^{\lambda_j})\times D^{4-\lambda_j}.
\]
This identification need not be equivariant. The disk factors are contractible, so $E_k$ on $H_j$ is pulled back from $O_j$. We have $\chi(P_j,Q_j)=(-1)^{\lambda_j}$, including the case $\lambda_j=0$ with $\partial D^0=\varnothing$. Lemma~\ref{torproduct} therefore gives an acyclic relative complex with torsion $|1-z_j|^{(-1)^{\lambda_j+1}}$.

Let $X_\pm=\{f\le a_\pm\}$ for regular values $a_-<a_+$ separated by a single critical value. Let $J$ index the critical orbits at that level and put $Z=X_-\cup\bigcup_{j\in J}H_j$. We triangulate each pair $(H_j,A_j)$ by subdividing a product of smooth triangulations. We then transfer the triangulation of $A_j$ to its image in $\partial X_-$. By the extension theorem for smooth triangulations \cite[Theorem~10.6]{M}, we can triangulate first the closure of the complement of the attaching regions in $\partial X_-$ and then $X_-$. Handles with $A_j=\varnothing$ form separate components.

The cells of $Z$ outside $X_-$ give a short exact sequence with compatible bases
\[
 0\longrightarrow C_*(X_-;E_k)\longrightarrow C_*(Z;E_k)
 \longrightarrow\bigoplus_{j\in J} C_*(H_j,A_j;E_k)\longrightarrow0 .
\]
Subdivision preserves relative torsion (see \cite{Mil} and \cite[Theorem~2.10]{N}). Hence if $C_*(X_-;E_k)$ is acyclic, then so is $C_*(Z;E_k)$, and multiplicativity gives
\[
 \tau(Z;E_k)=\tau(X_-;E_k)\prod_{j\in J}|1-z_j|^{(-1)^{\lambda_j+1}}.
\]
Rounding the corners identifies $Z$ with $X_+$ and preserves the induced local systems. By Chapman's topological invariance theorem \cite{Cha} (see also \cite[Remark~2.12]{N}), we may retriangulate $X_+$ at the next step. Starting with the empty sublevel, whose torsion is $1$, we obtain acyclicity and \eqref{product} by induction.
\end{proof}

\medskip
\noindent\textit{Signed orbit counts.}
Since $|1-\zeta^{kv}|=|1-\zeta^{-kv}|$, we group critical orbits by the pair $[v]=\{v,-v\}$, where $v\in\F_p^\times=\F_p\setminus\{0\}$.

\begin{corollary}\label{detect}
Let $M$ be a closed connected oriented five-manifold with $\pi_1(M)$ identified with $\F_p$ for an odd prime $p$. For an effective circle action with orbit class $u\ne0$, choose an equivariant Morse function with orientable positive and negative normal bundles. For each critical orbit $O_j$, let $\lambda_j$ be its index and $d_j$ the order of its isotropy subgroup. The signed count
\[
 n_{[v]}=\sum_{j:\,[u d_j^{-1}]=[v]}(-1)^{\lambda_j}
\]
depends only on $M$ and the chosen identification of $\pi_1(M)$ with $\F_p$. If $n_{[v]}\ne0$, every effective circle action with orbit class $u'\ne0$ has an orbit for which one positive circuit represents $\pm v$. The order $d$ of its isotropy subgroup satisfies $u'd^{-1}=\pm v$.
\end{corollary}

\begin{proof}
\enlargethispage{1.5\baselineskip}
Consider any two pairs $(\rho_1,f_1)$ and $(\rho_2,f_2)$ of actions and equivariant Morse functions satisfying the hypotheses. We allow $\rho_1=\rho_2$ with $f_1\ne f_2$. Write $n^{(i)}_{[v]}$ for the signed count associated with $(\rho_i,f_i)$. Grouping the factors in \eqref{product} gives
\[
 \tau_k(M)=\prod_{[v]\in\F_p^\times/\{\pm1\}}
                  |1-\zeta^{kv}|^{-n^{(i)}_{[v]}},\qquad i=1,2.
\]
Both products compute the same torsion, since $k$ and the fixed identification $\pi_1(M)\cong\F_p$ determine $E_k$. Set $b_{[v]}=n^{(1)}_{[v]}-n^{(2)}_{[v]}$.

Dividing the second product by the first gives
\begin{equation}\label{ratio}
 \prod_{[v]} |1-\zeta^{kv}|^{b_{[v]}}=1\qquad (1\le k<p).
\end{equation}
For fixed $v\ne0$, the numbers $\zeta^{kv}$ with $1\le k<p$ are precisely the nontrivial $p$th roots of unity. Evaluating $1+x+\cdots+x^{p-1}=\prod_{k=1}^{p-1}(x-\zeta^{kv})$ at $x=1$ gives $\prod_{k=1}^{p-1}|1-\zeta^{kv}|=p$. Multiplying \eqref{ratio} over $k$ now yields $p^{\sum_{[v]}b_{[v]}}=1$, so $\sum_{[v]}b_{[v]}=0$.

For $v\ne0$, set $a_v=b_{[v]}$. Then $a_v=a_{-v}$ and, since $p$ is odd, $\sum_{v\ne0}a_v=2\sum_{[v]}b_{[v]}=0$. Pairing $v$ with $-v$ gives
\[
 \prod_{v\ne0}(\zeta^{kv}-1)^{a_v}
 =\prod_{[v]}\big((\zeta^{kv}-1)(\zeta^{-kv}-1)\big)^{b_{[v]}}
 =\prod_{[v]}|1-\zeta^{kv}|^{2b_{[v]}}=1
\]
by \eqref{ratio}. Franz's independence lemma \cite{Franz}, in the form of \cite[Theorem~3.2]{W}, states that a symmetric family of integers with sum zero satisfying these identities for every $1\le k<p$ must vanish. Consequently $b_{[v]}=0$ for every $[v]$, proving independence of both the action and the function.

For any effective circle action with orbit class $u'\ne0$, choose a special equivariant Morse function as in Section~\ref{critical}. Lemma~\ref{torsion} applies. If $n_{[v]}\ne0$, some critical orbit has isotropy order $d$ satisfying $[u'd^{-1}]=[v]$.
\end{proof}

\section{Cyclic quotients and the sharp lower bound}\label{quotients}
For fixed $r$, one positively curved metric on $X_{2r+1}$ descends to every $M_{r,p}$. We compute $\mathcal I(M_{r,p})$ from the four critical orbits of a height function lifted from $S^2\times S^2$.

\subsection{The circle bundle and the lifted action}\label{bundle}
Fix an integer $r\ge1$ and set $A=2r+1$. We identify $S^3$ with the unit quaternions and $\mathbb R^3$ with the purely imaginary quaternions, using the standard basis $\ii,\jj,\kk=\ii\jj$. For $I(t)=\exp(\ii t)$ and $J(t)=\exp(\jj t)$, the circle actions
\[
 R_t(u,v)=(uI(t),vI(-At)),\qquad L_t(u,v)=(J(t)u,J(t)v)
\]
on $S^3\times S^3$ commute, and $R$ acts freely. Set $X_A=(S^3\times S^3)/R$ and denote the orbit of $(u,v)$ by $[u,v]_R$. The map $[u,v]_R\mapsto [u]\in S^3/S^1=S^2$ defines a principal $S^3$-bundle with $S^3$ acting by left multiplication on $v$. Changing a local Hopf section from $u$ to $uI(\theta)$ gives $[uI(\theta),v]_R=[u,vI(A\theta)]_R$. The transition loop contracts in $S^3$, so the bundle is trivial and $X_A$ is diffeomorphic to $S^2\times S^3$.

The two Hopf projections together define a circle bundle
\[
 \pi\colon X_A\longrightarrow S^2\times S^2,\qquad
 [u,v]_R\longmapsto(P_1,P_2)=(-u\ii u^{-1},-v\ii v^{-1}).
\]
Here $S^2$ is the sphere of unit imaginary quaternions. The character $(I(\sigma),I(\tau))\mapsto I(A\sigma+\tau)$ of the torus acting by right multiplication on the two factors has kernel $R$. Thus the fiber circle acts by $[u,v]_R\mapsto[u,vI(\phi)]_R$. The Hopf transition functions $a_1,a_2$ give the transition function $a_1^A a_2$ for $\pi$. Hence $c_1(\pi)=(A,1)$ in the basis of Hopf classes. The diagonal $S^3$-action $k[u,v]_R=[ku,kv]_R$ restricts to $L$ for $k=J(t)$.

\subsection{An invariant metric on the cover}\label{metricsec}
Ge, Jiang, Qian and Tuschmann \cite[Proposition~2.1]{GJQT} established the case $A=3$ of the following proposition.

\begin{proposition}\label{metric}
For every odd integer $A\ge3$, the manifold $X_A$ admits an $L$-invariant metric of positive sectional curvature.
\end{proposition}

We prove Proposition~\ref{metric} in Appendix~\ref{appmetric} by adapting the perturbation in \cite[Sections~3--5]{GJQT}. The main step is to combine spherical harmonics of degrees $A-1$ and $A+1$ so that the average in \eqref{mean} never vanishes. Ottenburger \cite[Theorem~1.1]{ON} proved that the tensors in \cite[Sections~5--7]{O} can be chosen invariant under the normalizer of the circle. Our proof does not rely on the positivity assertion of \cite[Theorem~8.4]{O} discussed in \cite[Section~4]{ON}.

\subsection{The cyclic quotient and its critical orbits}\label{residual}
The freeness criterion below is a special case of Ottenburger's theorem \cite[Theorem~1.2]{ON} with $(a,b)=(A,1)$ and weights $w_+=r+1$, $w_-=r$.

Conjugation by $J(t)$ rotates both spheres through $2t$ about the $\jj$-axis. For $t\not\equiv0\pmod\pi$, only the four pairs of poles are fixed. Since $A$ is odd, $L_\pi=R_\pi$. Hence $L$ has kernel $\{0,\pi\}$ on $X_A$, and the effective circle $T$, parametrized by $\theta=2t$ modulo~$2\pi$, acts freely away from the four fibers over the poles.

Over a pair of poles $(\epsilon_1\jj,\epsilon_2\jj)$, with $\epsilon_i=\pm1$, we have $u^{-1}\jj u=-\epsilon_1\ii$ and $v^{-1}\jj v=-\epsilon_2\ii$. Thus
\[
 L_t[u,v]_R=[uI(-\epsilon_1t),vI(-\epsilon_2t)]_R
            =[u,vI(-(A\epsilon_1+\epsilon_2)t)]_R.
\]
The element of $T$ with parameter $\theta$ rotates the fiber through $w\theta$, where $w=-\frac{A\epsilon_1+\epsilon_2}{2}\ne0$. Thus the fiber is a single orbit whose isotropy subgroup has order $|w|$, namely $r+1$ for equal signs and $r$ for opposite signs. When $r=1$, the latter two orbits are free.

The subgroup $C_p\subset T$ of order $p$ acts freely if and only if $\gcd(p,r(r+1))=1$. Fix a prime $p>(2r+1)(r+1)$. Then $C_p$ acts freely and, since $T$ is connected, preserves orientation. Set $M_{r,p}=X_A/C_p$ and write $[x]=C_px$.

For $a\in T$, the class $aC_p$ fixes $[x]$ precisely when $ax\in C_px$. Hence $(T/C_p)_{[x]}=T_xC_p/C_p\cong T_x$, since $T_x\cap C_p=\{1\}$. The residual circle acts effectively because it has free orbits. One positive turn at $[x]$ lifts to $s\mapsto L_{\frac{\pi s}{p}}x$, $0\le s\le1$. We identify $\pi_1(M_{r,p})\cong C_p$ with $\F_p$ by sending the deck transformation $L_{\frac{\pi}{p}}$ to $1$. The residual action then has orbit class $1$.

\medskip
\noindent\textit{The four critical orbits.}
The height $h(P_1,P_2)=P_1\cdot\jj+2P_2\cdot\jj$ pulls back to a $T$-invariant function on $X_A$ and descends to $M_{r,p}$. Since $\pi$ is a submersion, the critical set of $h\circ\pi$ consists of the four fibers over the pairs of poles. Each projects to a single $T/C_p$-orbit. On the unit sphere the Hessian of a linear height function is minus its value times the metric. Thus at $(\epsilon_1\jj,\epsilon_2\jj)$ the Hessian of $h$ is $-\epsilon_1 g_{S^2}\oplus(-2\epsilon_2g_{S^2})$. The table records the height, index and isotropy order of each critical orbit.
\[
\begin{array}{c|cccc}
 (\epsilon_1,\epsilon_2)&(-,-)&(+,-)&(-,+)&(+,+)\\ \hline
 h&-3&-1&1&3\\
 \text{index}&0&2&2&4\\
 \text{order of the isotropy subgroup}&r+1&r&r&r+1
\end{array}
\]
We average a connection on $\pi$ over $T$ and use its connection metric. Along each critical fiber, $d\pi$ identifies the normal Hessian of $h\circ\pi$ with the Hessian of $h$. The descended function is therefore equivariant Morse. The positive and negative eigenspaces are sums of tangent planes to the spheres. Deck transformations rotate these planes, so both normal bundles descend with their orientations. Lemma~\ref{torsion} applies.

By \eqref{turn}, one positive circuit of a critical orbit represents $r^{-1}$ or $(r+1)^{-1}$ in $\F_p$. These classes are distinct up to sign since $p>2r+1$. All four indices are even, so the signed counts of Corollary~\ref{detect} are
\[
 n_{[r^{-1}]}=n_{[(r+1)^{-1}]}=2,\qquad n_{[v]}=0\quad\text{otherwise}.
\]
The product formula \eqref{product} gives
\[
 \tau_k(M_{r,p})=
 |1-\zeta^{k r^{-1}}|^{-2}|1-\zeta^{k(r+1)^{-1}}|^{-2}
 \qquad(1\le k<p).
\]

\subsection{The sharp bound and the proof of Theorem~\ref{main}}
The residual action gives $\mathcal I(M_{r,p})\le r+1$. The two nonzero signed counts give the reverse inequality.

\begin{proposition}\label{sharp}
Let $r\ge1$ be an integer and $p>(2r+1)(r+1)$ a prime. Let $\rho$ range over all effective circle actions on $M_{r,p}$ with nonzero orbit class. Then
\begin{equation}\label{minimax}
    \mathcal I(M_{r,p})=\min_\rho\ \max_{x\in M_{r,p}} |K_\rho(x)|=r+1 .
\end{equation}
Under the above identification, every minimizing action has orbit class $\pm1$ and admits orbits with isotropy subgroups of orders $r$ and $r+1$.
\end{proposition}

\begin{proof}
Choose any minimizing action $\rho$, which exists by Section~\ref{orbits}. Write $u\ne0$ for its orbit class and set $D=\max_x|K_\rho(x)|=\mathcal I(M_{r,p})$. The residual action gives $D\le r+1$.

By Corollary~\ref{detect}, the two nonzero signed counts yield orbits whose isotropy subgroups have orders $1\le d,e\le D$ satisfying
\[
 ud^{-1}=\pm r^{-1},\qquad ue^{-1}=\pm(r+1)^{-1}
 \qquad\text{in }\F_p .
\]
Eliminating $u$ gives $(r+1)d\equiv\pm re\pmod p$. Since $D\le r+1$,
\[
 0<(r+1)d+re\le(2r+1)D\le(2r+1)(r+1)<p.
\]
This excludes the minus sign. Since $|(r+1)d-re|<p$, we obtain $(r+1)d=re$ in $\Z$. As $\gcd(r,r+1)=1$, we have $r+1\mid e$. Now $1\le e\le D\le r+1$ forces $e=D=r+1$ and $d=r$. Substitution gives $u=\pm1$.
\end{proof}

\begin{proof}[Proof of Theorem~\ref{main}]
For fixed $r$, the $L$-invariant metric of Proposition~\ref{metric} descends to each quotient $M_{r,p}=X_A/C_p$. As the quotient maps are local isometries, the pinching ratio is independent of $p$. Each $M_{r,p}$ is closed and orientable, with universal cover $X_A$ diffeomorphic to $S^2\times S^3$. Hence $\pi_1(M_{r,p})\cong C_p\cong\Z/p\Z$ and $\pi_2(M_{r,p})\cong\pi_2(X_A)\cong\Z$.

Suppose, for contradiction, that \eqref{limit} fails. Then for some $\delta>0$ there are integers $r_i\to\infty$ and primes $p_i>(2r_i+1)(r_i+1)$ with $\pin(M_{r_i,p_i})>\delta$. By the definition of $\pin$, we can choose and rescale metrics $g_i$ on $M_{r_i,p_i}$ so that $\delta\le\sec_{g_i}\le1$.

Bishop's volume comparison theorem gives a uniform upper bound $V_\delta$ for the volumes of the universal covers with the lifted metrics. Since the covering degree is $p_i$, for any $x_i\in M_{r_i,p_i}$ we have
\[
 \operatorname{vol}_{g_i}(B_1(x_i))\le \operatorname{vol}_{g_i}(M_{r_i,p_i})
 \le \frac{V_\delta}{p_i}\longrightarrow0.
\]
Thus every Gromov--Hausdorff convergent subsequence collapses in the sense of Section~\ref{frameinput}. Since $p_i>p_0(\delta)$ for all sufficiently large $i$, Proposition~\ref{collapse} gives $\mathcal I(M_{r_i,p_i})\le C(\delta)$.

Combining this bound with Proposition~\ref{sharp}, we obtain
\[
 r_i+1=\mathcal I(M_{r_i,p_i})\le C(\delta),
\]
contradicting $r_i\to\infty$. This proves \eqref{limit}.
\end{proof}

\appendix
\section{Construction of the invariant metric}\label{appmetric}
\setlength{\abovedisplayskip}{4pt plus 2pt minus 2pt}
\setlength{\belowdisplayskip}{4pt plus 2pt minus 2pt}
\subsection{The curvature criterion}
We retain the notation of Section~\ref{bundle}, writing $p,q$ for the base points $P_1,P_2$. We distinguish the complex imaginary unit $\imag$ from the quaternionic unit $\ii$. For $q_1,q_2\in S^3$ and $z=e^{\imag\phi}$, write $[q_1,q_2,z]$ for $[q_1,q_2 I(\phi)]_R$. The equivalence relation is
\begin{equation}\label{phase}
 (q_1,q_2,z)\sim(q_1 I(\sigma),q_2 I(\tau),e^{-\imag(A\sigma+\tau)}z).
\end{equation}
Let $V=\partial_\phi$ generate the fiber circle. Following \cite[(3.2)]{GJQT}, we take the product of three copies of the unit round $S^3$ and a circle of radius $\epsilon>0$. Let $g_\epsilon$ be the quotient metric on $X_A$ induced by
\[
 (u,v,w,e^{\imag\theta})\longmapsto [w^{-1}u,w^{-1}vI(-\theta)]_R .
\]
Right translations on the third $S^3$ factor induce the diagonal left action on $X_A$, and rotation of the circle factor generates $-V$. Thus $g_\epsilon$ is $L$-invariant and $V$ is Killing.

For $u\in S^3$ and $z\in S^1$, consider the cylinder
\begin{equation}\label{cylinder}
 c_{u,z}(x,y)=[uJ(x),uJ(x+y),z],\qquad
 x\in\mathbb R/\pi\Z,\quad 0\le y\le\frac{\pi}{2}.
\end{equation}
Since $A$ is odd, \eqref{phase} gives $c_{u,z}(x+\pi,y)=c_{u,z}(x,y)$. For a symmetric $2$-tensor $B$, let $B_{ij}$ denote the entries of $c_{u,z}^*B$ in $(x,y)$. A dot denotes differentiation in $\phi$ with $u,x,y$ fixed, entrywise for matrices. Set
\[
 \mathcal D B=\partial_{xy}B_{12}-\frac{1}{2}(\partial_{yy}B_{11}+\partial_{xx}B_{22}),
 \qquad \dot f=\partial_\phi f.
\]

\begin{lemma}\label{perturb}
Let $H,Q$ be smooth symmetric $2$-tensors on $X_A$ with $H(V,\cdot)=Q(V,\cdot)=0$. On each cylinder let $S$ be the matrix of $c_{u,z}^*H$. Suppose that for some $\gamma>0$ the following conditions hold on every cylinder.
\begin{equation}\label{codazzi}
 \partial_y S_{11}=\partial_x S_{12},\qquad
 \partial_y S_{12}=\partial_x S_{22},\qquad
 4\mathcal D Q-\det\dot S\ge\gamma .
\end{equation}
For each sufficiently small $\epsilon>0$, the metric $g_{\epsilon,s}=g_\epsilon+sH+s^2\epsilon^{-2}Q$ has positive sectional curvature for all sufficiently small $s\ne0$.
\end{lemma}

\begin{proof}
We adapt the arguments of \cite[Lemmas~3.1 and 4.1]{GJQT}, keeping track of the weight $A$. Let $g^\circ$ be the quotient metric on $X_A$ induced by the product of the unit round metrics on $S^3\times S^3$. At $[u,v]_R$ write $\xi=(a,b)$ if $\xi$ has horizontal lift $(au,bv)$, where $a,b$ are imaginary quaternions. The $R$-direction is $(-p,Aq)$. Let $K\colon\mathbb R^3\to T_{[u,v]_R}X_A$ denote the infinitesimal diagonal left action and $K^*$ its adjoint for the Euclidean metric and $g^\circ$. Then
\[
 p\cdot a=Aq\cdot b,\qquad \nu(\xi):=g^\circ(V,\xi)=-q\cdot b,\qquad K^*\xi=a+b .
\]
Only the first identity involves $A$ explicitly. Set $C_\epsilon=\mathrm{Id}+KK^*+\epsilon^{-2}V\otimes\nu$, where $(V\otimes\nu)\xi=\nu(\xi)V$. At $w=1$, $\theta=0$, the horizontal lift of $C_\epsilon\xi$ is $(au,bv,-a-b,-\epsilon^{-2}\nu(\xi))$. Let $g_\infty$ be the quotient metric obtained by omitting the circle factor. The lift formula gives $g_\epsilon^{-1}=g_\infty^{-1}+\epsilon^{-2}V\otimes V$.

We take $R_g(X,Y,Y,X)$ to be the sectional curvature for orthonormal $X,Y$. For a plane $\Pi$ with $g^\circ$-orthonormal basis $\xi=(a,b)$, $\eta=(c,d)$, O'Neill's submersion formula \cite{One}, applied as in \cite[(3.3)--(3.4)]{GJQT}, gives
\[
 \begin{aligned}
 \Phi(\Pi,s)&:=R_{g_{\epsilon,s}}(C_\epsilon\xi,C_\epsilon\eta,C_\epsilon\eta,C_\epsilon\xi),\\
 \Phi(\Pi,0)&\ge |a\times c|^2+|b\times d|^2+|(a+b)\times(c+d)|^2 .
 \end{aligned}
\]
The three cross products vanish precisely on planes spanned by $(N,0),(0,N)$ with $|N|=1$ and $N\perp p,q$. Vary the plane and its base point, starting with this orthonormal basis. If all three cross products have zero first variation, the first two force $\delta b,\delta c$ to be parallel to $N$. Since $N\cdot(\delta b+\delta c)=0$ by orthogonality, an infinitesimal rotation of the basis makes both variations zero. The third cross product then gives $\delta a=\delta d=\delta N$ since both variations are perpendicular to $N$. Linearizing horizontality gives $d(p\cdot N)=0$ and $A\,d(q\cdot N)=0$. These constraints are independent even at $p=\pm q$, since we may vary $p,q$ separately along $N$ and $A\ne0$. Thus the common kernel on the Grassmann bundle equals the tangent space to the zero set. By compactness the normal Hessian of the sum of squares has a positive lower bound independent of $\epsilon$ for fixed~$A$.

These planes are tangent to the cylinders \eqref{cylinder}, where $N=u\jj u^{-1}$ and the coordinate fields are $e_1=(N,N)$, $e_2=(0,N)$. For this local calculation we extend \eqref{cylinder} to all real $y$. For $\xi=(a_1N,a_2N)$, the product geodesic starting with the horizontal lift of $C_\epsilon\xi$ remains horizontal since $N\perp p,q$ \cite[proof of Lemma~3.1]{GJQT}. It projects to a straight line of velocity $(2a_1+a_2,a_2-a_1)$ in $(x,y)$. These velocities fill $\mathbb R^2$, so the cylinders are flat and totally geodesic. In the basis $(N,0),(0,N)$, $C_\epsilon$ has matrix $\left(\begin{smallmatrix}2&1\\1&2\end{smallmatrix}\right)$. Thus $\Phi(\Pi,0)=0$ on these planes, and its normal Hessian inherits the preceding lower bound.

The transverse coordinates used in \cite[proof of Lemma~4.1]{GJQT} project to independent latitude directions on the two spheres, even at the endpoints. The variation estimates use only these coordinates, the flat planes just described, the inverse metric formula and the Killing property of $V$. The first two identities in \eqref{codazzi} cancel the potentially singular term in the mixed derivative. The calculation leading to \cite[(4.3)]{GJQT} thus gives, on the flat locus at $s=0$,
\[
 \partial_s\Phi=0,\qquad |d_\Pi\partial_s\Phi|=O(1),\qquad
 \frac{1}{2}\partial_s^2\Phi\ge\frac{9\gamma}{4\epsilon^2}-O(1).
\]
Here $d_\Pi$ denotes differentiation on the Grassmann bundle. The factor $9$ comes from squaring the determinant of $C_\epsilon$ on the flat plane. The bounds are uniform on the flat locus as $\epsilon\to0$ for fixed $A,H,Q$. Let $D$ be the normal Hessian of $\Phi(\cdot,0)$. As in Fang and Wu \cite[(3)]{FW}, minimizing in the normal directions decreases the coefficient of $s^2$ by at most $\frac{1}{2}\|D^{-1}\|\,|d_\Pi\partial_s\Phi|^2=O(1)$ \cite[proof of Lemma~4.1]{GJQT}. Fix $\epsilon$ small enough that the positive term of order $\epsilon^{-2}$ dominates this loss. By compactness, $\Phi>0$ for small $s\ne0$. Invertibility of $C_\epsilon$ ensures that this tests every plane.
\end{proof}

\subsection{The invariant perturbation}
\begin{proof}[Proof of Proposition~\ref{metric}]
\textit{A nonvanishing average.}
Put $m=A-1=2r$. For $w\in S^3$ write $v=w^{-1}\jj w=v_{\ii}\ii+v_{\jj}\jj+v_{\kk}\kk$. Define
\[
 D(v)=(v_{\jj}-\imag v_{\kk})^m,\qquad
 U(w)=D(v)(1+\imag v_{\ii}^2).
\]
Left multiplication by $J(t)$ preserves $U$, whereas replacing $w$ by $wI(\sigma)$ rotates $v$ about $\ii$ through $-2\sigma$. Hence
\begin{equation}\label{weight}
 U(wI(\sigma))=e^{2m\imag\sigma}U(w).
\end{equation}
On each cylinder define the real functions $F,G$ and their averages $a,b$ by
\[
 F+\imag G=\frac{z^2}{2\imag}U(uJ(x)),\qquad
 a=\langle F\rangle_x,\quad b=\langle G\rangle_x,\qquad
 \langle f\rangle_x=\frac{1}{\pi}\int_0^\pi f(x)\,dx .
\]
Let $t=\jj\cdot(u\jj u^{-1})$ and let $P_\ell$ denote the Legendre polynomial normalized by $P_\ell(1)=1$. We claim that
\begin{equation}\label{mean}
 \dot a+\imag\dot b=z^2\left(P_m(t)+
 \frac{\imag}{2m+3}\big(P_m(t)-P_{m+2}(t)\big)\right).
\end{equation}
The polynomial $D$ is harmonic of degree $m$. For the Euclidean Laplacian $\Delta$ on $\mathbb R^3$ we have
\[
 \Delta(v_{\ii}^2D)=2D,\qquad \Delta(|v|^2D)=(4m+6)D.
\]
Thus $v_{\ii}^2D-\frac{1}{2m+3}|v|^2D$ is harmonic of degree $m+2$. As $x$ runs through one period, $J(-x)u^{-1}\jj uJ(x)$ makes one full rotation about the $\jj$-axis at height $t$. The rotational average of a degree-$\ell$ spherical harmonic $Y$ is $Y(\jj)P_\ell(t)$, since it is a polynomial satisfying $((1-t^2)f')'+\ell(\ell+1)f=0$ with value $Y(\jj)$ at $1$. At $\jj$ the two harmonics equal $1$ and $-\frac{1}{2m+3}$. Averaging and then differentiating in $\phi$ gives \eqref{mean}.

The polynomials $P_m$ and $P_{m+2}$ have no common zero. Indeed, the recurrence
\[
 (\ell+1)P_{\ell+1}(t)=(2\ell+1)tP_\ell(t)-\ell P_{\ell-1}(t)
\]
with $\ell=m+1$ gives $P_{m+1}(t)=0$ at any nonzero common root. Iteration gives $P_0(t)=0$, a contradiction. At zero the recurrence gives $P_m(0)\ne0$ since $m$ is even. Thus \eqref{mean} and compactness give $\dot a^2+\dot b^2\ge2c$ for some $c=c(A)>0$.

\smallskip
\noindent\textit{Interpolation.}
We follow \cite[(5.1)--(5.2)]{GJQT}. Let $\mathcal P$ assign to each mean-zero periodic function of $x$ its mean-zero periodic primitive. Write $\mathcal P^2=\mathcal P\circ\mathcal P$ and use primes for $y$-derivatives. Choose disjoint collars of the endpoints $e\in\{0,\frac{\pi}{2}\}$ whose closures lie in $\{\cos(4y)>\frac{1}{2}\}$. Let $\chi$ be a smooth function with values in $[0,1]$, equal to zero on the collars and one where $\cos(4y)\le\frac{1}{2}$. For any $\eta>0$, the logarithmic cutoff construction in \cite[(5.1)]{GJQT} gives $\alpha>0$ and a smooth function $h$ supported in the collars such that
\[
 h(y)=y-e\quad\text{near each }e,\qquad
 (\alpha+|h|)|h''|\le\eta .
\]
On each cylinder prescribe the entries of the pullbacks of $H$ and $Q$ by
\begin{equation}\label{entries}
\begin{aligned}
 S_{11}&=\alpha F+h\,\partial_xG, & Q_{11}&=-\frac{c}{16}\sin^2(2y),\\
 S_{12}&=b+h'(G-b), & Q_{12}&=0,\\
 S_{22}&=-\frac{\chi a}{\alpha}+h''\mathcal P(G-b), &
 Q_{22}&=\frac{1}{2}\chi\dot a\,\mathcal P^2(\dot F-\dot a).
\end{aligned}
\end{equation}
The first two identities in \eqref{codazzi} hold with common values $h'\partial_x G$ and $h''(G-b)$, respectively. Since $\partial_x^2\mathcal P^2$ is the identity on mean-zero functions,
\[
 4\mathcal D Q-\det\dot S=
 \begin{cases}
 \dot b^2+\chi\dot a^2+c\cos(4y) & \text{off the collars},\\
 \dot S_{12}^2+c\cos(4y)+O(\eta) & \text{on the collars}.
 \end{cases}
\]
Off the collars, the expression is at least $c$ if $\cos(4y)\le\frac{1}{2}$, since then $\chi=1$, and at least $\frac{c}{2}$ otherwise. On the collars, smoothness of $F,G$ on the compact parameter space gives $|\dot S_{11}\dot S_{22}|\le C(A)(\alpha+|h|)|h''|\le C(A)\eta$. Thus \eqref{codazzi} holds with $\gamma=\frac{c}{4}$ for sufficiently small $\eta$.

\smallskip
\noindent\textit{Smooth extension and invariance.}
Over $p=\pm q$, a point may lie on several cylinders. Following \cite[proof of Proposition~2.1]{GJQT}, we first realize \eqref{entries} near both endpoints by tensors independent of the choice of cylinder. For $Z\in T_{[q_1,q_2,z]}X_A$, put $(X_1,X_2)=d\pi(Z)$ and
\[
 W_1(Z)=p\times X_1,\qquad W_2(Z)=q\times X_2-p\times X_1 .
\]
We write $W_a$ for $W_a(Z)$ when $Z$ is clear. For $a=1,2$ and an imaginary quaternion $W$, define
\[
 \zeta_a(W)=\frac{1}{2}\big((q_a^{-1}Wq_a)_{\jj}
                 -\imag(q_a^{-1}Wq_a)_{\kk}\big).
\]
On \eqref{cylinder}, with $N=u\jj u^{-1}$ and $(e_1,e_2)=(\partial_x,\partial_y)$, we have $p\times q=N\sin(2y)$, $W_a(e_b)=2\delta_{ab}N$ and $\zeta_a(2N)=1$. Set $y=\frac{1}{2}\arccos(p\cdot q)$ and
\[
 \xi_0=\frac{h(y)}{\sin(2y)}(p\times q),\qquad
 K_0=\frac{z^2}{2\imag}U(q_1),\qquad
 K_1=\frac{z^2}{2\imag}dU_{q_1}(\xi_0 q_1).
\]
Near $e$, put $t=y-e$. The ratio $\frac{h(y)}{\sin(2y)}=\pm\frac{t}{\sin(2t)}$ is analytic in $t^2$ and hence smooth in $p\cdot q=\pm\cos(2t)$. On each cylinder $K_0=F+\imag G$ and $K_1=h\,\partial_x K_0$.

Under \eqref{phase}, $\zeta_1$ and $\zeta_2$ acquire factors $e^{2\imag\sigma}$ and $e^{2\imag\tau}$, respectively. By \eqref{weight}, both $K_0$ and $K_1$ acquire the factor
\[
 e^{-2\imag(A\sigma+\tau)}e^{2m\imag\sigma}=e^{-2\imag(\sigma+\tau)} .
\]
For $K_1$ this follows by differentiating \eqref{weight} along $\exp(s\xi_0)q_1$. The factors cancel in the following quadratic forms, so both descend to $X_A$.
\[
\begin{aligned}
 H_0(Z,Z)&=\operatorname{Re}\big((\alpha K_0-\imag K_1)\zeta_1(W_1)\zeta_2(W_1)\big)\\
         &\quad+2\operatorname{Im}\big(K_0\zeta_1(W_1)\zeta_2(W_2)\big),\\
 Q_0(Z,Z)&=-\frac{c}{64}|p\times q|^2|X_1|^2 .
\end{aligned}
\]
In the basis $(e_1,e_2)$, the pullbacks of $H_0$ and $Q_0$ have the respective matrices
\[
 \begin{pmatrix}\alpha F+h\,\partial_xG&G\\G&0\end{pmatrix},
 \qquad
 \begin{pmatrix}Q_{11}&0\\0&0\end{pmatrix}.
\]
Near both endpoints these matrices agree with \eqref{entries}, since $h'=1$ and $h''=\chi=0$.

In the interior, set $N=\frac{p\times q}{|p\times q|}$ and choose $u\in S^3$ such that $-u\ii u^{-1}=p$ and $u\jj u^{-1}=N$. Then $q_1=uI(\sigma)$ and $q_2=uJ(y)I(\tau)$ for some $\sigma,\tau$. The point is $c_{u,z'}(0,y)$ with $z'=e^{\imag(A\sigma+\tau)}z$. Replacing $u$ by $-u$ adds $\pi$ to both angles, leaving $z'$ unchanged since $A$ is odd. The equivalence \eqref{phase} also preserves $z'$. Local smooth choices of $u$ and the identity $U(-w)=U(w)$ thus give smooth, well-defined entries.

The one-forms $\lambda_a(Z)=\frac{1}{2} N\cdot W_a$ satisfy $\lambda_a(e_b)=\delta_{ab}$. For each of $H_0$ and $Q_0$, let $E$ be the prescribed matrix in \eqref{entries} minus the matrix of its pullback at $(0,y)$. Adding $\sum_{a,b=1}^2 E_{ab}\lambda_a\otimes\lambda_b$ to the corresponding tensor gives $H$ and $Q$, respectively. The corrections vanish near the endpoints and extend smoothly by zero. The entries agree with \eqref{entries} for every $x$ because replacing $u$ by $uJ(x)$ translates the angular variable, and both averaging and $\mathcal P$ commute with translation.

Both tensors annihilate $V$ because $d\pi(V)=0$. Under $L_t$, base vectors rotate by conjugation by $J(t)$, each $q_a$ becomes $J(t)q_a$ and $z$ stays fixed. Thus $\zeta_a(W_b)$, $K_0$, $K_1$, the forms $\lambda_a$ and the prescribed entries are invariant. Lemma~\ref{perturb} now gives the required $L$-invariant metric.
\end{proof}

\medskip
\noindent\textit{Acknowledgments.} We thank Prof.~Jian Ge for suggesting this problem, for his guidance throughout this work, and for many fruitful discussions. We also thank Prof.~\mbox{Xiaochun Rong} for his encouragement and support over the years.

\section*{Disclosure of AI use}
We used ChatGPT to help with calculations and to edit the English text. We take full responsibility for the mathematical content.

\end{document}